\documentclass[11pt,reqno]{amsart}
\usepackage[letterpaper,textwidth=6.12in,textheight=9.00in,centering]{geometry}

\usepackage[T1]{fontenc}
\usepackage{lmodern,microtype,mathtools,amssymb,xcolor,needspace}
\definecolor{links}{RGB}{30,64,96}
\usepackage[colorlinks=true,linkcolor=links,citecolor=links,urlcolor=links,bookmarksnumbered=true]{hyperref}
\hypersetup{pdftitle={The tree amplituhedron for m=4 is a closed ball},pdfsubject={Topology of the tree amplituhedron}}
\usepackage[capitalize]{cleveref}
\makeatletter
\AddToHook{env/lemma/begin}{\cref@constructprefix{lemma}{\cref@result}\@ifundefined{cref@lemma@name}{\def\@tempa{lemma}}{\def\@tempa{\csname cref@lemma@name\endcsname}}\protected@edef\@currentlabelname{\@tempa}}
\makeatother
\newtheorem{theorem}{Theorem}[section]
\newtheorem{proposition}[theorem]{Proposition}
\newtheorem{lemma}[theorem]{Lemma}
\newtheorem{example}[theorem]{Example}
\numberwithin{equation}{section}
\newcommand{\R}{\mathbb R}
\newcommand{\Dsk}{B}
\newcommand{\Gr}{\operatorname{Gr}}
\newcommand{\intr}{\operatorname{int}}
\newcommand{\lk}{\operatorname{lk}}
\newcommand{\cK}{\mathcal K}
\newcommand{\cO}{\mathcal O}
\newcommand{\cF}{\mathcal F}
\newcommand{\A}{\mathcal A}
\newcommand{\hrefdoi}[1]{\href{https://doi.org/#1}{\nolinkurl{#1}}}
\newcommand{\arx}[1]{\href{https://arxiv.org/abs/#1}{arXiv:#1}}
\title[The amplituhedron is a ball]{The amplituhedron is a ball}
\author{Thomas Lam}
\email{{\href{mailto:tfylam@umich.edu}{tfylam@umich.edu}}}
\address{Department of Mathematics, University of Michigan, Ann Arbor, MI.}

\begin{document}
\begin{abstract}
We show that the tree amplituhedron for the physical case $m= 4$ is a closed ball.
\end{abstract}
\maketitle

\section{Introduction}\label{sec:intro}

\subsection{Main result}
Let $k\ge1$ and $n\ge k+m$. A positive linear map $Z:\R^n\to\R^{k+m}$ is one for which every maximal minor, with columns in increasing order, is strictly positive. Such a map induces a rational map $p_Z: \Gr(k,n) \to \Gr(k,k+m)$, sending $C \in \Gr(k,n)$ to $Z(C)$.  The image of the totally nonnegative Grassmannian $\Gr_{\geq0}(k,n)$ under $p_Z$ is the \emph{(tree) amplituhedron} $\A_{n,k,m}(Z)$ inside the Grassmannian $\Gr(k,k+m)$.  The amplituhedron was introduced by Arkani-Hamed and Trnka \cite{AT}, who connected the physical $m = 4$ amplituhedron to the study of scattering amplitudes in planar $\mathcal N=4$ super Yang--Mills theory.  

The amplituhedron is a Grassmannian analogue of a cyclic polytope.  More generally, relaxing the positivity condition on $Z$, one obtains the larger class of \emph{Grassmann polytopes} \cite{LamGP, Karp}.  It is natural to ask which combinatorial and topological properties of polytopes extend to Grassmann polytopes.  In this direction, a well-known conjecture asserts that the amplituhedron is a closed ball for every positive choice of the external data $Z$; see for example \cite{GKL,LamICM}.

\begin{theorem}\label{thm:main}
For $k\ge1$, $n\ge k+4$, and every positive $Z:\R^n\to\R^{k+4}$, there is a homeomorphism of pairs
\[
 \bigl(\A_{n,k,4}(Z),\,\partial\A_{n,k,4}(Z)\bigr)
 \ \cong\ \bigl(\Dsk^{4k},\,S^{4k-1}\bigr).
\]
Here $\Dsk^d$ (resp. $S^d$) is the closed ball (resp. sphere) and the boundary on the left is taken in the real Grassmannian $\Gr(k,k+4)$.
\end{theorem}

At $k=1$ the amplituhedron is a convex realization of a cyclic polytope \cite{AT,LamGP} and thus \cref{thm:main} holds. Karp and Williams proved the closed ball result for $m=1$ by identifying the amplituhedron with the bounded complex of a cyclic hyperplane arrangement \cite[Cor.~6.18]{KW}. Galashin, Karp and Lam proved that the totally nonnegative Grassmannian is a closed ball, which gives the case $n=k+m$, and proved the ball theorem for the cyclically symmetric amplituhedron when $m$ is even \cite[Thms.~1.1 and~1.2]{GKL}.  Bloch and Karp generalized this result from cyclically symmetric data to twisted Vandermonde data \cite[Thm.~1.7]{BK}.  Blagojevi\'c, Galashin, Pali\'c and Ziegler established the closed-ball result for even $m$ and $n=k+m+1$, as well as contractibility results for Grassmann polytopes \cite{BGPZ}.  While writing this, we noticed the very recent preprint of Hernandez Juan \cite{HernandezJuan} giving a closed ball result for $m = 2$.

The closed ball result and more general regularity theorems have been pursued in total positivity beyond the setting of the amplituhedron \cite{ALSConf,Hersh, GKLGP, GPIsing, BaoHeReg, HeXieWonderful, EvensKarpWonderful,HeSimpsonXie}.

\subsection{Strategy}
The ball theorem of \cite{GKL} uses a \emph{contractive flow} on the totally nonnegative Grasssmannian, and the following topological result that we recall.

\begin{lemma}[{\cite[Lemma 2.3]{GKL}}]\label[lemma]{lem:GKL}
Let $Q \subset \R^N$  be a smooth embedded submanifold of dimension $d \leq N$, and
$f: \R \times \R^N \to \R^n$ a contractive flow.  Suppose that $Q$ is bounded and satisfies the condition
\begin{equation}\label{eq:GKL}
f(t, \overline{Q}) \subset Q \mbox{ for $t > 0$.}
\end{equation}  Then the closure $\overline{Q}$ is homeomorphic to a closed ball of dimension $d$, and $\overline{Q} \setminus Q$ is homeomorphic to a sphere of dimension $d-1$.
\end{lemma}

To prove \cref{thm:main} we use a variant of \cref{lem:GKL}.  We are unable to produce a contractive flow on the amplituhedron $\A_{n,k,m}(Z)$, but instead we produce a \emph{short time flow} that we show satisfies a variant of \eqref{eq:GKL}.  We combine this with the knowledge that the interior of $\A_{n,k,m}(Z)$ is known to be an open ball by results of Even-Zohar, Lakrec, and Tessler \cite{ELT}.  The key topological result is the following, which we expect can be applied to other situations.

\begin{theorem}\label{thm:criterion}
Let $N$ be a semialgebraic $d$-manifold without boundary with $d\ge1$. Let $I \subset \R$ be an open interval containing $1$, let $B$ be a compact semialgebraic set, and let $p:I\times B\to N$ be continuous and semialgebraic. Write $p_u(c):=p(u,c)$ and
\[
       K_u:=p_u(B),\qquad O_u:=\intr_N K_u,\qquad F_u:=K_u\setminus O_u .
\]
Suppose the following conditions hold.
\begin{enumerate}
\item[\textup{(i)}] There is an open subset $M\subset B$ such that for all $u\in I$,
\[
          p_u^{-1}(O_u)=M,\qquad p_u|_M:M\xrightarrow{\sim}O_u,\qquad
          K_u=\overline{O_u},
\]
where the middle map denotes a homeomorphism and $O_u$ is nonempty.
\item[\textup{(ii)}] For $a<b$ in $I$, $K_b\subset O_a$.
\item[\textup{(iii)}] If $d\ge5$, then for each $y\in F_1$, $\dim p_1^{-1}(y)\le d-4$, with the fiber taken in $B$.
\end{enumerate}
Then $K_1$ is a compact topological $d$-manifold with boundary $F_1$. If moreover $O_1\cong\R^d$, then $(K_1,F_1)\cong(\Dsk^d,S^{d-1})$.
\end{theorem}

We apply \cref{thm:criterion} to the case where the image of $p_u$ for $u \in I$ is a one-parameter family of amplituhedra, and $B$ is the complex of positroid cells that give the BCFW triangulation in \cite{ELT}.  The condition (ii) of \cref{thm:criterion} is the new analogue of \eqref{eq:GKL}.  The condition (iii) is necessary to argue that the boundary $F_1$ is itself a manifold.

We review topological preliminaries in Section~\ref{sec:topology} and prove \cref{thm:criterion} in Section~\ref{sec:criterion}.  Section~\ref{sec:inputs} lists the amplituhedron properties used in the proof, and Section~\ref{sec:verification} verifies them.

\subsection{AI methodology}
The results of this work were developed in discussions with ChatGPT 6.2.  In particular, both the formulation and the proof of the new topological criterion \cref{thm:criterion} was obtained by ChatGPT.  The bulk of this text was AI-generated under the author's direction.  The author wrote the introduction and edited the remaining sections.

\subsection{Acknowledgements}
The author was supported by the National Science Foundation under grant DMS-2348799. 

\section{Topological preliminaries}\label{sec:topology}

A \emph{finite polyhedral pair} $(X,A)$ consists of a space $X$, a subspace $A$, and a homeomorphism of pairs from $(|P|,|Q|)$ onto $(X,A)$, where $P$ is a finite simplicial complex and $Q\subset P$ is a subcomplex. We refer to $P$ and $Q$ as a triangulation of the pair. For a simplex $\sigma$ of $P$, the \emph{link} $\lk_P\sigma$ consists of simplices $\tau$ disjoint from $\sigma$ for which $\sigma\cup\tau$ is a simplex of $P$. The \emph{open star} of a vertex $y$ is the union of the relative interiors of the simplices containing $y$. It is an open cone on $|\lk_P y|$. Away from the vertex a point $p$ in the open star has coordinates $(r,v)\in(0,1)\times|\lk_P y|$, where $r$ is one minus the barycentric coordinate of $p$ at $y$ and $v$ is obtained by normalizing the other coordinates. 

For the following result on semialgebraic sets, see \cite[Thm.~9.2.1, Prop.~2.2.7, and \S2.8]{BCR}.
\begin{lemma}\label{lem:semialgebraic}
A compact semialgebraic set with a closed semialgebraic subset is a finite polyhedral pair. A semialgebraic map $f:Y\to Z$ between semialgebraic sets has semialgebraic image and satisfies
\begin{equation}\label{eq:semialgebraic-dimension}
                  \dim f(Y)\le \dim Y,
\end{equation}
where $\dim$ denotes real semialgebraic dimension.
\end{lemma}

\begin{lemma}\label{lem:general-position}
Let $V$ be an open Euclidean $d$-ball and let $A\subset V$ be relatively closed and semialgebraic. If $\dim A\le d-3$, then $V\setminus A$ is path connected and simply connected.
\end{lemma}
\begin{proof}
Approximate a loop in the complement by a polygonal loop and take a piecewise linear filling in $V$. An arbitrarily small generic translation of the disk misses $A$, since $2+\dim A<d$ \cite[Lem.~1.4]{MPP}. The straight-line homotopies for the approximation and the translation keep the boundary in $V\setminus A$.  This proves the simply connected assertion.  The path connectedness is proved similarly.
\end{proof}

The \emph{local homology} at $x\in X$ is the relative homology group $H_i(X,X\setminus\{x\};\mathbb Z)$. At a point of the relative interior of an $s$-simplex $\sigma$ in a polyhedron, we have
\begin{equation}\label{eq:local-homology}
  H_i(X,X\setminus\{x\};\mathbb Z)
        \cong \widetilde H_{i-s-1}(\lk_X\sigma;\mathbb Z).
\end{equation}
For reduced homology the empty link is the sphere in dimension $-1$. A polyhedron is \emph{pure of dimension $d$} if every maximal simplex has dimension $d$. It is an \emph{integral homology $d$-manifold with boundary} if it is pure of dimension $d$ and its local homology at every point is either that of $\R^d$ or zero in all degrees. Its \emph{homology boundary} is the locus where the local groups are all zero.

\begin{lemma}[{\cite[Prologue, \S1.2]{Edwards}}]\label{lem:homology-boundary}
The homology boundary of a polyhedral homology $d$-manifold with boundary is a polyhedral homology $(d-1)$-manifold without boundary.
\end{lemma}

For the following result, see  \cite[Thm.~10.4.10]{Davis}. For $d=4$, the three-dimensional Poincar\'e theorem is used. 
\begin{theorem}\label{thm:edwards-freedman}
Let $X$ be a polyhedral homology $d$-manifold without boundary, with $d\ge3$. Then $X$ is a topological $d$-manifold if and only if every vertex link is simply connected.
\end{theorem}

For low dimensions, we have the following result.
\begin{lemma}\label{lem:low-dimensional}
A polyhedral homology $d$-manifold with boundary of dimension $1\le d\le3$ is a topological $d$-manifold with its homology boundary. In particular, a polyhedral homology manifold without boundary of dimension at most three is a topological manifold.
\end{lemma}

For a closed subset $F\subset X$, the \emph{$1$-locally co-connected} condition ($1$-LCC) is
\begin{equation}\label{eq:1lcc}
\begin{gathered}
 \text{For each $y\in F$ and neighborhood $U$ of $y$ in $X$, there is a neighborhood}\\[-1pt]
 \text{$V\subset U$ of $y$ such that every loop in $V\setminus F$ bounds a disk in $U\setminus F$.}
\end{gathered}
\end{equation}
An \emph{absolute neighborhood retract} is a metrizable space that retracts from a neighborhood whenever embedded as a closed subset of a metrizable space. Every finite polyhedron has this property. Indeed, it is a Euclidean neighborhood retract \cite[Cor.~A.8]{Hatcher}, and the Tietze extension theorem extends the coordinates of such a Euclidean embedding.

\begin{theorem}[Collaring criterion]\label{thm:collaring}
Let $X$ be a locally compact absolute neighborhood retract and $F\subset X$ a closed subset. Suppose $X\setminus F$ and $F$ are topological manifolds without boundary of dimensions $d$ and $d-1$, respectively. Suppose also that
\[
                   H_*(X,X\setminus\{y\};\mathbb Z)=0\qquad(y\in F)
\]
and that $F$ satisfies \eqref{eq:1lcc} in $X$. If $d\ge5$, or if $d=4$ and $(X,F)$ is a finite polyhedral pair, then $X$ is a topological manifold with boundary $F$.
\end{theorem}
For $d\ge5$, \cref{thm:collaring} is Ferry's collaring criterion \cite[\S5]{Ferry}, in the form stated in \cite[Thm.~8.5.6]{DV}. For a finite polyhedral pair in dimension four, double $X$ along $F$. By Mayer--Vietoris the double has the local homology of $\R^4$ at the seam, and \eqref{eq:1lcc} on each side gives $1$-LCC in the double. \cite[Thm.~9.3A and the remark following its statement]{FQ} give a normal line bundle along the seam. Its charts give half-space charts on the two sides.

\begin{lemma}\label{lem:euclidean-interior}
Let $X$ be a compact topological $d$-manifold with boundary, with $d\ge1$. If $\intr X\cong\R^d$, then $(X,\partial X)\cong(\Dsk^d,S^{d-1})$.
\end{lemma}
\begin{proof}
The statement is clear for $d=1$.  Assume $d \geq 2$.
Brown's collar theorem gives $X\simeq\intr X$ \cite[Thm.~2]{Brown}. Any punctured collar contains the exterior of a large Euclidean ball, which in turn contains a smaller punctured collar. The inclusion of the smaller collar in the larger one is a homotopy equivalence. Hence $\partial X$ is connected and, for $d\ge3$, simply connected. Poincar\'e--Lefschetz duality gives the homology of $S^{d-1}$ for $\partial X$. For $d\ge3$, generalized Poincar\'e identifies it with $S^{d-1}$ \cite[Thm.~10.3.3]{Davis}. For $d=2$, the boundary is a connected compact $1$-manifold without boundary, hence a circle. The closed-ball conclusion now follows from \cite[Thm.~3.10]{GKLreg}. 
\end{proof}

\section{Proof of \cref{thm:criterion}}\label{sec:criterion}

Write $K:=K_1$, $O:=O_1$, and $F:=F_1$. Let $\cK,\cO,\cF\subset I\times N$ be the unions of the slices $K_u,O_u,F_u$ respectively. The map
\[
         \Phi:I\times B\longrightarrow I\times N,\qquad
         \Phi(u,c):=(u,p_u(c)),
\]
is proper because it preserves the parameter and $B$ is compact. Thus $\cK=\operatorname{im}\Phi$ is closed in $I\times N$. By (i), $\Phi$ restricts to a continuous bijection $I\times M\to\cO$. Since $M$ is a $d$-manifold, invariance of domain makes this restriction an open embedding. In particular $\cO$ is open and the return map
\[
            R:\cO\longrightarrow O,\qquad R\bigl(\Phi(u,c)\bigr):=p_1(c)
                         \quad(c\in M)
\]
is continuous.

For $w\in\cK$, define the nonempty compact set
\[
     \Gamma(w):=\{p_1(c):\Phi(u,c)=w\}.
\]
This set-valued map is upper semicontinuous, meaning that $\{w:\Gamma(w)\subset U\}$ is relatively open in $\cK$ whenever $U\subset K$ is relatively open. In fact its complement is the proper image of $I\times p_1^{-1}(K\setminus U)$. Condition (i) gives
\begin{equation}\label{eq:gamma}
  \Gamma(w)=\{R(w)\}\ (w\in\cO),\qquad
  \Gamma(w)\subset F\ (w\in\cF),\qquad
  \Gamma(1,x)=\{x\}\ (x\in K).
\end{equation}
\subsection{Homotopy into the interior}

\begin{lemma}\label{lem:half-space}
Under \textup{(i)} and \textup{(ii)}, every point $(1,y)$ with $y\in F$ has a neighborhood in $\cK$ with a semialgebraic homeomorphism onto $V\times[0,\eta)$, where $V$ is an open Euclidean $d$-ball and $\eta>0$. The face $V\times\{0\}$ corresponds to the part in $\cF$, and $V\times(0,\eta)$ to the part in $\cO$. The second coordinate is $h:=f(x)-u$ for a continuous semialgebraic function $f$.
\end{lemma}
\begin{proof}
Choose $a<1<b$ in $I$. By (ii), $y\in O_a$ and $y\notin K_b$. Both conditions persist on a semialgebraic coordinate ball about $y$ in $N$. On this ball set
\[
                   f(x):=\max\{u\in[a,b]:x\in K_u\}.
\]
The maximum exists by closedness of $\cK$. It is strictly greater than $a$ by openness of $\cO$, and strictly less than $b$ since $x\notin K_b$. For $u\in(a,b)$, strict nesting gives $x\in O_u$ when $u<f(x)$. Conversely, if $x\in O_u$, openness gives $x\in K_{u'}$ for some $u'>u$ in $(a,b)$. Also $x\notin K_u$ exactly when $u>f(x)$. These two open conditions give continuity of $f$, and $f(y)=1$. The graph of $f$ is semialgebraic since $\cK$ is a semialgebraic image by Lemma~\ref{lem:semialgebraic} and the maximum on $[a,b]$ is a semialgebraic condition. Shrink the ball and choose $\eta>0$ so that $f(x)-\eta>a$. Then $h=f(x)-u$ gives the claimed chart.
\end{proof}

\begin{lemma}\label{lem:fixed-lcc}
Under \textup{(i)} and \textup{(ii)}, $F$ is $1$-LCC in $K$.
\end{lemma}
\begin{proof}
For a neighborhood $U$ of $y\in F$, upper semicontinuity and \eqref{eq:gamma} give a chart as in Lemma~\ref{lem:half-space} inside $\{\Gamma\subset U\}$. Choose a neighborhood $U'\subset U$ of $y$ in $K$ whose fixed slice is contained in the chart. A loop in $U'\setminus F$, placed at $u=1$, bounds a disk in the contractible set $V\times(0,\eta)$. Applying $R$ gives a disk in $U\setminus F$ and preserves the initial loop by \eqref{eq:gamma}. This verifies \eqref{eq:1lcc}.
\end{proof}

\begin{lemma}\label{lem:inward}
Under \textup{(i)} and \textup{(ii)}, there is an $\epsilon>0$ and a continuous homotopy $P_s:K\to K$ for $0\le s\le\epsilon$ such that $P_0=\mathrm{id}_K$ and $P_s(K)\subset O$ for every $s>0$.
\end{lemma}
\begin{proof}
For $s>0$ small enough that $1-s\in I$, condition (ii) gives $K\subset O_{1-s}$. Define
\begin{equation}\label{eq:inward}
                  P_s(x):=R(1-s,x)\quad(s>0),\qquad P_0(x):=x .
\end{equation}
For $s>0$, $P_s(x)$ lies in $O$ and is jointly continuous in $(s,x)$. Upper semicontinuity of $\Gamma$ and $\Gamma(1,x)=\{x\}$ give continuity at $s=0$.
\end{proof}

\subsection{Local homology and low dimensions}

\begin{lemma}\label{lem:fixed-local-homology}
Under \textup{(i)} and \textup{(ii)}, the pair $(K,F)$ admits a finite triangulation, $K$ is a polyhedral homology $d$-manifold with homology boundary $F$, and $F$ is a polyhedral homology $(d-1)$-manifold without boundary.
\end{lemma}
\begin{proof}
The pair is compact and semialgebraic, with $F$ closed, so Lemma~\ref{lem:semialgebraic} gives a compatible triangulation. Each maximal simplex has relative interior open in $K$ and meeting the $d$-manifold $O$, by density. Thus $K$ is pure of dimension $d$. Its local homology on $O$ is that of $\R^d$. For $y\in F$, the homotopy in Lemma~\ref{lem:inward} preserves the pair $(K,K\setminus\{y\})$, and its map at positive time factors through $K\setminus\{y\}$. Hence the identity on $H_i(K,K\setminus\{y\};\mathbb Z)$ is zero for every $i$. This gives the homology manifold and its homology boundary. The assertion about $F$ follows from Lemma~\ref{lem:homology-boundary}.
\end{proof}

If $d\le3$, Lemmas~\ref{lem:fixed-local-homology} and \ref{lem:low-dimensional} make $K$ a manifold with boundary $F$. If $d=4$, Lemma~\ref{lem:low-dimensional} makes $F$ a topological $3$-manifold. Theorem~\ref{thm:collaring} then applies by Lemmas~\ref{lem:fixed-lcc} and \ref{lem:fixed-local-homology}. For $d\le4$, Lemma~\ref{lem:euclidean-interior} gives the ball conclusion when $O\cong\R^d$.  This completes the proof of \cref{thm:criterion} for $d \le 4$.

\subsection{Recognition in dimensions at least five}

When $d\ge5$, we additionally need the simple connectivity of boundary vertex links so that we can apply \cref{thm:edwards-freedman}.

\begin{lemma}\label{lem:boundary-sweep}
For $y\in F$, set
\begin{equation}\label{eq:sweep}
        A_y:=\Phi\bigl(I\times p_1^{-1}(y)\bigr)
            =\{w\in\cK:y\in\Gamma(w)\}.
\end{equation}
Then $A_y$ is closed in $\cK$, lies in $\cF$, and is semialgebraic of dimension at most $d-3$.
\end{lemma}
\begin{proof}
The equality follows from the definition of $\Gamma$. The set $A_y$ is closed by properness of $\Phi$, since $p_1^{-1}(y)$ is closed in $B$. Condition (i) puts every $c\in p_1^{-1}(y)$ in $B\setminus M$, so $p_u(c)\in F_u$ for all $u$. Finally $\Phi$ is semialgebraic, and \eqref{eq:semialgebraic-dimension} and (iii) give
\[
                  \dim A_y\le 1+\dim p_1^{-1}(y)\le d-3. \hfill \qedhere
\]
\end{proof}

Barycentrically subdivide the triangulation from Lemma~\ref{lem:fixed-local-homology} once so that $F$ is a \emph{full} subcomplex, meaning that every simplex with all vertices in $F$ belongs to $F$. Identify the pair with this realization. For a vertex $y\in F$, let $L:=\lk_K y$, $J:=\lk_F y$, and $H:=|L|\setminus|J|$. In the conical coordinates $(r,v)$ at $y$, $(0,1)\times H$ is the part of the open star in $O$.

\begin{lemma}\label{lem:angular}
For every compact $D\subset H$, there is a compact $D'\subset H$ containing $D$ such that all maps $S^j\to H\setminus D'$ extend to $\Dsk^{j+1}\to H\setminus D$ for $j=0,1$.
\end{lemma}
\begin{proof}
Fix $0<b_0<1$. The compact set
\[
            Q_D:=\{y\}\cup\{(r,v):0<r\le b_0,\ v\in D\}\subset K
\]
meets $F$ only at $y$. Choose a chart $V\times[0,\eta)$ from Lemma~\ref{lem:half-space} at $(1,y)$ so small that every $\Gamma$-value on it lies in the truncated open star $r<b_0$, including its vertex. Choose $r_0>0$ with the entire copy of $|L|$ at radius $r_0$ in the fixed slice lying in this chart.

Let $U_D$ consist of points $w$ in the chart with $\Gamma(w)\cap Q_D=\varnothing$. This is relatively open. On $h=0$ it is precisely the complement of $A_y$ in the face by \eqref{eq:gamma} and \eqref{eq:sweep}. Lowering $h$ to zero at fixed base coordinate $x$ defines a homotopy on the copy of $|L|$ at $r_0$. It keeps the copy of $|J|$ fixed, since those points are already on the face, and they lie in $U_D$ by the fixed-slice identity in \eqref{eq:gamma}. Compactness gives an open neighborhood $W$ of $|J|$ in $|L|$ whose entire homotopy lies in $U_D$. Shrink $W$ to miss $D$ and take $D':=|L|\setminus W$.

Place a given map $\gamma:S^j\to H\setminus D'$ at radius $r_0$ in the fixed slice and apply the lowering homotopy. The resulting map into the face misses $A_y$. In the face coordinates $V$, the portion of $A_y$ in the chart is relatively closed and semialgebraic of dimension at most $d-3$ by Lemmas~\ref{lem:half-space} and \ref{lem:boundary-sweep}. Lemma~\ref{lem:general-position} extends the lowered map over a disk in the face avoiding $A_y$. Together with the lowering homotopy this gives a disk in $U_D$ whose boundary is the original fixed-slice map at radius $r_0$.

Translate this compact disk a sufficiently small distance in the positive $h$-direction. The translation stays in $U_D$ and finishes in the strict interior. On the rim, the short translation homotopy lies in $h>0$ even at its starting points, since $\gamma$ takes values in $H$. Attach that homotopy to restore the prescribed boundary. Applying $R$ to the disk now gives a filling in $O$ with $0<r<b_0$, avoiding $Q_D$. Angular projection gives the required disk in $H\setminus D$.
\end{proof}

\begin{lemma}\label{lem:boundary-links}
If $d\ge5$, the link in $F$ of every vertex of $F$ is path connected and simply connected.
\end{lemma}
\begin{proof}
Fix a vertex $y\in F$ and let $L,J,H$ be as above. By Lemma~\ref{lem:fixed-local-homology} and \eqref{eq:local-homology}, $J$ has the homology of $S^{d-2}$. Let $b_J(v)$ be the sum of the barycentric coordinates of $v\in |L|$ on vertices of $J$. Fullness means that $|J|=\{b_J=1\}$. For $0<a<1$ the neighborhood $U_a:=\{b_J>a\}$ in $|L|$ retracts onto $|J|$ by normalizing the coordinates on those vertices and setting the others to zero. This is the usual simplicial neighborhood retraction; see for example \cite[Ch.~3]{RS}. Put $W_a:=U_a\setminus |J|$. The sets $H\setminus W_a$ are compact in $H$, and every compact subset of $H$ is disjoint from $W_a$ for $a$ sufficiently close to $1$.

Fix $a$. Applying Lemma~\ref{lem:angular} to $D=H\setminus W_a$ gives an $a'>a$ such that maps $S^j\to W_{a'}$, $j=0,1$, extend in $W_a$. Given a map $S^j\to |J|$, place it at some fixed positive radius in the open star of $y$. Apply the homotopy of Lemma~\ref{lem:inward} for a small positive time, then take angular coordinates. For small enough time the whole motion has angular coordinates in $U_{a'}$, by compactness of the original image and continuity. At the positive time the angular coordinates lie in $W_{a'}$, since the moved points are in $O$. Fill the new map in $W_a$, then compose the disk and the preceding angular homotopy with the retraction $U_a\to |J|$. This extends the original map in $|J|$. The $j=0$ case gives path connectivity, and the $j=1$ case gives simple connectivity.
\end{proof}

For $d\ge5$, Lemmas~\ref{lem:fixed-local-homology} and \ref{lem:boundary-links} verify the hypotheses of Theorem~\ref{thm:edwards-freedman} for $F$, so $F$ is a topological $(d-1)$-manifold. The finite polyhedron $K$ is a locally compact absolute neighborhood retract and $K\setminus F=O$ is a topological $d$-manifold. The local homology and $1$-LCC hypotheses of Theorem~\ref{thm:collaring} are Lemmas~\ref{lem:fixed-local-homology} and \ref{lem:fixed-lcc}, respectively. Thus $K$ is a topological manifold with boundary $F$. If $O\cong\R^d$, Lemma~\ref{lem:euclidean-interior} identifies the pair with $(\Dsk^d,S^{d-1})$. This completes the proof of Theorem~\ref{thm:criterion}.

\section{Proof of \cref{thm:main}}\label{sec:inputs}

Write $[n]:=\{1,\ldots,n\}$. Represent a point $C\in\Gr(k,n)$ by the row span of a rank-$k$ matrix $X$. Its Pl\"ucker coordinates are the ordered $k\times k$ minors $\Delta_J(X)$, $J\subset[n]$, up to a common nonzero scalar. The totally nonnegative Grassmannian $\Gr_{\ge0}(k,n)$ consists of the planes for which a representative can be chosen with all $\Delta_J(X)\ge0$. The positive Grassmannian $\Gr_{>0}(k,n)$ is defined by requiring strict inequalities. A \emph{positroid cell} of $\Gr_{\ge0}(k,n)$ consists of the planes with a given set of positive Pl\"ucker coordinates. The nonempty cells are smooth semialgebraic cells. Their closures are unions of the cell itself and lower-dimensional cells \cite{Post,GKLreg}.

Fix $k\ge2$, $n\ge k+4$, and set $d:=4k$. The target Grassmannian is $\Gr(k,k+4)$. For positive external data $Z$, write $p_Z(C):=Z(C)$, $K_Z:=\A_{n,k,4}(Z)$, $O_Z:=\intr_G K_Z$, and $F_Z:=K_Z\setminus O_Z$. Total positivity of a square matrix will mean positivity of every minor with both its rows and columns listed in increasing order.

\Needspace{8\baselineskip}
\begin{proposition}\label[proposition]{prop:inputs}
The amplituhedron satisfies the following properties for every positive choice of the external data.
\begin{enumerate}
\item[\textup{(A1)}] There is a compact semialgebraic subset $B\subset \Gr_{\geq 0}(k,n)$ and a relatively open subset $M\subset B$, both independent of $Z$, such that
\[
          p_Z(B)=K_Z=\overline{O_Z},\qquad
          (p_Z|_B)^{-1}(O_Z)=M,\qquad
          p_Z|_M:M\xrightarrow{\sim}O_Z
\]
with the last map a homeomorphism. Moreover, $B$ is a union of closures of $d$-dimensional positroid cells, and $B\setminus M$ is a union of positroid cells of dimension at most $d-1$.
\item[\textup{(A2)}] There is a semialgebraic one-parameter group $g_u\in\mathrm{GL}_n(\R)$, $u>0$, with $g_1=1$ and $g_{ab}=g_a g_b$, whose ordered minors are all positive when $u>1$. For each $Z$, on an open interval $I$ about $1$, $Z_u:=Zg_u$ is positive and the map
\[
                I\times B\longrightarrow \Gr(k,k+4),\qquad (u,C)\longmapsto p_{Z_u}(C)
\]
is continuous and semialgebraic. Its images are strictly nested, in that $K_{Z_b}\subset O_{Z_a}$ for $a<b$ in $I$.
\item[\textup{(A3)}] For $y\in F_Z$, the restricted fiber $B\cap p_Z^{-1}(y)$ has dimension at most $d-5$.
\item[\textup{(A4)}] $O_Z$ is homeomorphic to $\R^d$.
\end{enumerate}
\end{proposition}

Assuming \cref{prop:inputs}, we now prove the main result.
\begin{proof}[Proof of Theorem~\ref{thm:main}]
For $k=1$, the amplituhedron is a cyclic polytope and the result is well-known.

For $k\ge2$, use Proposition~\ref{prop:inputs} with $N=\Gr(k,k+4)$ and $p_u=p_{Z_u}|_B$. Properties (A1) and (A2) give conditions (i) and (ii) of Theorem~\ref{thm:criterion}, the stronger estimate (A3) implies condition (iii), and (A4) gives the Euclidean interior. The theorem identifies the required pair with $(\Dsk^{4k},S^{4k-1})$.
\end{proof}

\section{Proof of \cref{prop:inputs}}\label{sec:verification}

\begin{lemma}\label{lem:rank}
If $Z:\R^n\to\R^r$ has positive ordered maximal minors and $1\le k\le r\le n$, it is injective on every $C\in \Gr_{\geq 0}(k,n)$. The rational map $p_Z: \Gr(k,n) \to \Gr(k,r)$ given by $C \mapsto Z(C)$ restricts to a smooth submersion on the open set of  $\Gr(k,n)$ on which $Z$ is injective.  The map $p_Z$ varies semialgebraically with $(Z,C)$ for positive $Z$.
\end{lemma}
\begin{proof}
The first statement is \cite[Lemma 15.6]{LamGP}.  The remaining statements are straightforward.
\end{proof}

\subsection{The BCFW triangulation and its boundary}
Let $\mathcal I$ be the four-element subsets of $[n]$ of the form $\{i,i+1,j,j+1\}$, where indices are taken cyclically.  For $I_0\in\mathcal I$, let $\R^{I_0}:=\operatorname{span}\{e_i:i\in I_0\}$, and set
\[
  T:=\{C\in \Gr_{\geq0}(k,n):C\cap \R^{I_0}\ne0\text{ for some }I_0\in\mathcal I\},
\]
a closed union of positroid cells $\Pi_{f,>0}$ that is independent of $Z$. The \emph{twistor coordinate} $\langle I_0 \rangle$ is the $(k+m) \times (k+m)$ determinant obtained by adjoining $z_i:=Ze_i$, $i\in I_0$, to a representing matrix of $Y$.  Applying the Cauchy--Binet formula, we have
\[
     \langle I_0 \rangle = \pm \sum_{ |J|=k,\ J\cap I_0=\varnothing}  \Delta_J(X)\Delta_{I_0\cup J}(Z).
    \]
 Thus the pullback of the union of the vanishing sets $\{\langle I_0 \rangle = 0\} \cap \Gr_{\geq 0}(k,n)$ as $I_0$ varies is equal to $T$. 

Take $B$ to be the union of the closures of the standard BCFW positroid cells of \cite{ELT}, and $M:=B\setminus T$. These cells have dimension $d$, and their images are disjoint open subsets with dense union in $K_Z$ \cite[Thm.~1.5]{ELT}. Thus $K_Z=\overline{O_Z}$ and $p_Z(B)=K_Z$ by compactness. Corollary~8.8 of \cite{ELT} identifies $F_Z$ with the points where a twistor coordinate $\langle I_0 \rangle$ for $I_0 \in \mathcal I$ vanishes. The preceding expansion proves $p_Z^{-1}(F_Z) \cap \Gr_{\geq 0}(k,n)=T$, and thus $(p_Z|_B)^{-1}(O_Z)=M$. \cite[Lemma~9.3]{ELT} makes $p_Z|_M$ a homeomorphism onto $O_Z$, and \cite[Theorem~9.2]{ELT} gives $O_Z\cong\R^d$ \cite{ELT}. Every cell in $B\cap T$ is a proper boundary cell of a BCFW cell, since each BCFW cell maps into $O_Z$. This gives the dimension bound on $B\setminus M$ and proves (A1) and (A4).

\subsection{Positivity improving flow}

Let $E_{i,j}$ denote the elementary matrix and put
\[
      e:=\sum_{i=1}^{n-1}\sqrt{i(n-i)}\,E_{i,i+1}, \qquad
      g_u:=\exp((\log u)(e+e^{\mathsf T}))\quad (u>0).
\]
The group law $g_{ab}=g_a g_b$ follows from the exponential. To see that it is semialgebraic, use the basis
\[
 b_j:=\sqrt{\binom{n-1}{j}}\,x^{n-1-j}y^j,\qquad 0\le j\le n-1,
\]
of homogeneous polynomials of degree $n-1$ in two variables. In this basis $e$ represents $x\partial_y$ and $e^{\mathsf T}$ represents $y\partial_x$. The polynomials $(x+y)^{n-1-j}(x-y)^j$ diagonalize $e+e^{\mathsf T}$, with eigenvalues $n-1-2j$. Thus the entries of $g_u$ are Laurent polynomials in $u$ and the map $u \mapsto g_u$ is semialgebraic.

The assertion that every ordered minor of $g_u$ is positive for $u>1$ is straightforward.

All maximal minors of $Z_u=Zg_u$ remain positive for $u$ in a sufficiently small open interval $I$ about $1$.  If $a<b$ in $I$, Cauchy--Binet gives $g_{b/a}\Gr_{\geq 0}(k,n)\subset \Gr_{>0}(k,n)$. The image $p_{Z_a}(\Gr_{>0}(k,n))$ is open in $\Gr(k,k+4)$ by the submersion assertion of Lemma~\ref{lem:rank}. The group law gives
\[
   K_{Z_b}
      =p_{Z_a}(g_{b/a}\Gr_{\ge0}(k,n))
      \subset p_{Z_a}(\Gr_{>0}(k,n))
      \subset O_{Z_a}.
\]
This proves (A2).

\begin{example}
We give an explicit formula for $g_u$ for $n = 6$.
Set $J:=\operatorname{diag}(1,-1,1,-1,1,-1)$ and take the column vectors
\[
\begin{aligned}
v_1&:=(\sqrt{10},\sqrt2,-2,-2,\sqrt2,\sqrt{10})^T,\\
v_3&:=(\sqrt5,3,\sqrt2,-\sqrt2,-3,-\sqrt5)^T,\\
v_5&:=(1,\sqrt5,\sqrt{10},\sqrt{10},\sqrt5,1)^T.
\end{aligned}
\]
Then 
\[
g_u=\frac1{32}\sum_{r\in\{1,3,5\}}
\left(u^r v_rv_r^T+u^{-r}(Jv_r)(Jv_r)^T\right).
\]
\end{example}

\subsection{Dimension of boundary fibers}

Let $y\in F_Z$ and $E_y:=B\cap p_Z^{-1}(y)$.

For $C\in E_y$ let $c_i^*$ be the $i$-th coordinate functional restricted to $C$, and write $S:=\{i:c_i^*\ne0\}$. Every subset of at most $k+4$ columns of $Z$ is independent, since it extends to a set with positive maximal minor. When $|S|\le k+4$, the map $Z|_{\R^S}$ is injective. Thus $C$ is the unique inverse image of the plane $y$ under this restriction whenever a lift on $S$ exists. These supports contribute only finitely many points.

Suppose $|S|\ge k+5$. Use $Z$ to identify $C$ with $y$, and let $q:\R^{k+4}\to\R^{k+4}/y$ be the quotient. The positive diagonal torus in $\mathrm{GL}_n(\R)$ preserves each positroid cell $\Pi_{f,>0}$.  Varying the $i$-th coordinate of $\R^n$ by $e^t$ gives the following tangent vector to the image of the cell at $y$:
\begin{equation}\label{eq:tangent}
               (qz_i)\otimes c_i^*\in\operatorname{Hom}(C,\R^{k+4}/y).
\end{equation}
Indeed the derivative on $v\in C$ is $c_i^*(v)z_i$, taken modulo $y$. Choose $v$ outside the finitely many proper hyperplanes $\ker c_i^*$ for $i\in S$. Evaluation at $v$ maps the span of \eqref{eq:tangent} onto the span of $qz_i$, $i\in S$. The $z_i$ on this support span $\R^{k+4}$, so evaluation is onto the four-dimensional quotient. In particular $p_Z$ has differential of rank at least four on the cell at $C$.

The cell containing $C$ is in $B\cap T$ and has dimension at most $d-1$. Locally, the fiber is contained in the common level set of four target coordinate functions whose pullbacks have independent differentials on the cell.  Thus the fiber, restricted to a positroid cell in $T$, has dimension $\leq d - 5$. Taking the finite union of cell fibers and the finite contribution from small supports proves (A3), since $d\ge8$.

\end{document}